\documentclass[11pt,a4paper,reqno]{amsart}
\usepackage[T1]{fontenc}
\usepackage{lmodern}
\usepackage[hmargin=27mm,vmargin=25mm,headheight=14pt]{geometry}
\usepackage{amssymb}
\usepackage[hidelinks]{hyperref}
\hypersetup{
  pdftitle={Complex Interpolation: Even Two Compact Endpoints Are Not Enough},
  pdfauthor={Rados\l aw Szwedek},
  pdfsubject={Compact contractions and the ball measure of noncompactness under Calderon's lower complex method},
  pdfkeywords={Complex interpolation, compact operators, measure of noncompactness, Banach couples, Fourier coefficients}}

\newcommand{\D}{\mathbb D}
\newcommand{\T}{\mathbb T}
\newcommand{\C}{\mathbb C}
\newcommand{\Z}{\mathbb Z}
\newcommand{\ov}{\overline}
\newcommand{\eps}{\varepsilon}
\newcommand{\ind}{\mathbf 1}
\newcommand{\norm}[1]{\lVert #1\rVert}
\newcommand{\FL}{FL^\infty}
\newcommand{\dist}{\operatorname{dist}}
\newtheorem*{theorem}{Theorem}
\newtheorem*{corollary}{Corollary}
\theoremstyle{remark}
\newtheorem*{remark}{Remark}
\theoremstyle{plain}
\newtheorem{lemma}{Lemma}
\title[Even two compact endpoints are not enough]{Complex Interpolation:\\
  Even Two Compact Endpoints Are Not Enough}
\author{Rados\l aw Szwedek}
\address{Faculty of Mathematics and Computer Science,\newline
\hspace*{\parindent}Adam Mickiewicz University in Pozna\'n, Poland}
\date{22 December 2026; revised 23 December 2026}

\begin{document}
\begin{abstract}
For every $\eps>0$ we construct a single inclusion of Banach couples
whose endpoint restrictions are compact contractions, yet whose ball
measure of noncompactness exceeds $1-\eps$ at every interior parameter
of Calder\'on's lower complex method. This answers Question~C of Cwikel
and Janson in the negative. Reflection gives compactness at both ends.
Omitting low Fourier modes forces the rows of every interior covering
centre to tend to zero, while a moving diagonal tends to one before rescaling.
\end{abstract}
\maketitle

\section{A moving row}

In complex interpolation one point can be worth more than two.
Let $T$ be a linear map of Banach couples with bounded restrictions
$T_s:A_s\to B_s$, $s=0,1$.
Cwikel \cite[\S2]{Cw} proved that compactness at one \emph{interior}
point of Calder\'on's lower scale implies compactness throughout the
open interval. Cwikel and Janson \cite[\S1]{CJ06} asked whether the same
follows from compactness at endpoint $0$ (Question~C) or at both ends
(Question~$\mathrm C_2$). We show that $T$ can be compact at \emph{both}
ends and noncompact at \emph{every} interior point.

In 1960 Krasnosel'ski\u{\i} \cite[Theorem~1]{Kr} proved the compact analogue of Riesz--Thorin for
$L^p$ spaces when the target exponent at the compact end is finite.
In 1964 Lions and Peetre \cite[Ch.~V, \S2]{LP} treated the cases
$A_0=A_1$ and $B_0=B_1$, while Calder\'on \cite[\S9.6]{Ca} and
Persson \cite{Pe} assumed approximation conditions on the target couple.
For the real method $(\cdot)_{\theta,q}$, Hayakawa \cite{Ha} proved in 1969
that two compact ends suffice for $1\le q<\infty$. Cobos and Peetre
\cite[Corollary~3.5]{CP} proved that one compact end suffices when one
couple is ordered. In 1992 Cwikel \cite{Cw} and, independently, Cobos,
K\"uhn and Schonbek \cite{CKS} proved this for arbitrary couples and
$1\le q\le\infty$.

For the complex method, Cobos, K\"uhn and Schonbek \cite[Theorem~3.2]{CKS}
assumed lattice structure on both sides. It suffices that the source spaces be Banach function
lattices on a common measure space
\cite[Corollary~7(c)]{CK}; a target version holds under additional
hypotheses \cite{CwL}. It also suffices that $A_0$ \cite[Theorem~9]{CK}
or $B_0$ \cite[Corollary~2.5]{CR2} be UMD.
Yet, as Cwikel and Rochberg recall \cite[\S2]{CR}, Kalton expected
a counterexample.\footnote{For
proposed general proofs see \cite{Fr,P21,P}. On the error in
\cite[Remark~7]{Fr} see \cite[\S1]{Sz}; we discuss step~5 of \cite{P} in \S4.}

For a bounded operator $S:E\to F$ write $\beta(S)$ for the ball
(Hausdorff) measure of noncompactness \cite[\S2]{Sz}: the infimum of
$\rho>0$ for which finitely many closed balls of radius $\rho$, centred
anywhere in $F$, cover the image of the closed unit ball of $E$.
Under their respective approximation hypotheses on the target couple,
Teixeira and Edmunds \cite{TE} and the author \cite[Theorem~3.1]{Sz} obtained
$\beta(T_\theta)\le C\beta(T_0)^{1-\theta}\beta(T_1)^\theta$.
Without such hypotheses, how large can the left-hand side be for
contractions when both factors vanish?

\begin{theorem}
For every $\eps>0$ there are complex Banach couples $(A_0,A_1)$ and
$(B_0,B_1)$ and a single inclusion $T:A_0+A_1\hookrightarrow B_0+B_1$
whose restrictions $A_s\to B_s$ are compact contractions, $s=0,1$.
For the lower complex method, $T_\theta:[A_0,A_1]_\theta\to[B_0,B_1]_\theta$ satisfies
\[
  \boxed{\quad 1-\eps<\beta(T_\theta)\le\norm{T_\theta}\le1
                         \qquad(0<\theta<1).\quad}
\]
\end{theorem}

\begin{corollary}
Question~C has a negative answer: take $\eps=1/2$; compact maps have $\beta=0$.
\end{corollary}

A ball about zero gives $\beta(T_\theta)\le\norm{T_\theta}$. For the lower
bound the order of the quantifiers matters. For each $\rho>0$, Nazarov
\cite[\S4]{CJ06} constructed coordinatewise analytic discs in $\ell^\infty$
whose values at the origin are pairwise at distance one. At each boundary
point, $N(\rho)$ balls of radius $\rho$ suffice to cover the values there.
The family of discs depends on $\rho$.
Here we fix two compact unit-ball images first. Given any finite list
of interior centres, we then find a row on which all the centres are
small and one image is large. Pairwise separation alone would lose a
factor of two.

\subsection*{The target}
Why rows? Cwikel and Janson \cite[Theorem~14 and Remark~15]{CJ} proved
the one-sided result for maps into one copy of $(\FL,FL^\infty_1)$.
For the countable $\ell^\infty$-sum, a positive answer would settle Question~C in full
\cite[pp.~354--356]{CKM}, \cite[Proposition~2.1]{CJ06}. The issue is
uniformity across the copies. For the roles of equicontinuity and Fourier
tails see \cite{Sc} and \cite[Theorem~3.2]{CFM}.
Here we omit the low frequencies in each row.

Let $\D$ be the unit disc and use Haar probability $\mu$ on $\T=\partial\D$
and its powers. For an integer $J\ge256$ and $s=0,1$ put
\[
 Y_s=\ell^\infty_{m\ge256}(FL^\infty_s),\qquad
 B_s=\{\lambda\in Y_s:\lambda_{m,k}=0\ \text{if }m<J\text{ or }|k|<m\}.
\]
As in \cite[\S4]{CJ}, identify a bounded sequence $(f_m)$ in $L^\infty(\T)$
with the array
\[
  \lambda_{m,k}=e^{-sk}\widehat f_m(k),\qquad
  \widehat f_m(k)=\int_\T f_m(\xi)\xi^{-k}\,d\mu(\xi),\qquad
  \norm{\lambda}_{Y_s}=\sup_m\norm{f_m}_\infty .
\]
Fourier uniqueness gives injections into the common array space with
the product topology. Each entry is continuous, so $B_s$ is closed.

\subsection*{The norm}
Give $X_0+X_1$ the norm $\norm x=\inf_{x=a+b}(\norm a_{X_0}+\norm b_{X_1})$.
Use bounded continuous functions on $0\le\Re z\le1$ into this sum,
holomorphic inside, with bounded continuous traces in the endpoint norms.
The \emph{cost} is the larger trace supremum. The space $[X_0,X_1]_\theta$
consists of their values at $\theta$, normed by the infimum of costs
\cite[\S\S1--4]{Ca}. Requiring decay of the traces gives the same infimum:
multiply by $e^{\delta(z-\theta)^2}$ and let $\delta\downarrow0$.

\subsection*{What a centre can see}
Fix $0<\theta<1$. Write $Y_\theta=[Y_0,Y_1]_\theta$, $B_\theta=[B_0,B_1]_\theta$ and
$r=e^{-\theta}$. For $y\in Y_\theta$ and $\xi\in\T$ put
\[
  (\mathcal E_N y)_m(\xi)=\sum_{|k|\le N}
  \left(1-\frac{|k|}{N+1}\right)e^{k\theta}y_{m,k}\xi^k .
\]
These probes are bounded by $\norm y_{Y_\theta}$. Indeed, replace $\theta,y$ by
$z,\lambda(z)$ for \emph{any} representative. The finite sum is bounded
on the strip by continuity of the entries on the sum space. On $\Re z=s$
the weights cancel, leaving a Fej\'er mean at $\xi e^{i\Im z}$, bounded
by the trace norm. Apply the three-lines theorem and take the infimum.

Store the coefficient of $w^j$ at $k=-j$ for \emph{all} $j\in\Z$.
A Laurent polynomial $p_m(w)$ in row $m$ then gives the endpoint function
$\xi\mapsto p_m(e^{-s}\ov\xi)$. In particular, if $y$ has this row,
\begin{equation}\label{probe}
        |p_m(r)|=\lim_N|(\mathcal E_N y)_m(1)|\le\norm y_{Y_\theta}.
\end{equation}
For $y\in Y_\theta$ the means converge \emph{uniformly} in $m,\xi$.
Indeed, on $Y_0\cap Y_1$ the coefficients have the summable majorant
\[
 |e^{k\theta}y_{m,k}|\le
  \min\big(e^{k\theta}\norm y_{Y_0},e^{-k(1-\theta)}\norm y_{Y_1}\big).
\]
Uniform convergence extends by density \cite[\S9.3]{Ca} and contractivity.
For $y\in B_\theta$, $\norm y_{Y_\theta}\le\norm y_{B_\theta}$ and each
mean vanishes in rows $m>N$. Thus the limit $\mathcal E y$ satisfies
\[
 \sup_m\norm{(\mathcal E y)_m}_\infty\le\norm y_{B_\theta},
 \qquad \norm{(\mathcal E y)_m}_\infty\longrightarrow0 .
\]

\subsection*{The design}
At $w=t=r$ a high power of $t$ is small, but every power of $w/t$ equals one.

\begin{lemma}\label{columns}
For every $J\ge256$ there are polynomials $W_{mn}(w,t),L_n(w)$, $m,n\ge J$, satisfying
\begin{equation}\label{bounds}
  w^mt^n\mid W_{mn},\quad w^n\mid L_n,\quad
  \norm{W_{mn}}_{\T^2}\le3,\quad \norm{L_n}_{\T}\le1,\quad L_n(1)\to1 .
\end{equation}
Moreover $\norm{\Im L_n}_{\T}\le\delta_n:=n^{-2}+2\pi n^{-50}$.
For fixed $n$ the $t$-degrees of the $W_{mn}$ are bounded independently
of $m$. For $t\ne0$ put
\begin{equation}\label{column}
  U_{mn}(w,t)=W_{mn}(w,t)+\ind_{\{m=n\}}L_n(w/t),\qquad
  U_n(t)=(U_{mn}(\cdot,t))_{m\ge J}.
\end{equation}
Pad $U_n$ by zero in rows $m<J$. One can choose $h_n$ holomorphic near
$\ov\D$, of modulus at most one on $\ov\D$, so that $h_n(r)\to1$ for
each fixed $r\in\D$ and the family
$K=\{h_n(t)U_n(t):n\ge J,\ t\in\T\}$ is relatively compact in $Y_0$
and lies in the closed ball about zero of radius $1+16/(J-1)+1/J$.
\end{lemma}

\subsection*{Turning loops into unit balls}
The closed absolutely convex hull $D$ of a nonempty relatively compact set in $Y_s$
is compact: a finite $\eps$-net puts the hull within $\eps$ of a bounded
finite-dimensional set. The gauge of $D$ is a norm on $\operatorname{span}D$
by boundedness, with unit ball $D$ by closedness. A gauge-Cauchy sequence
$(u_n)$ converges in $Y_s$ to some $u$. For each $\eps>0$, $u_m-u_n\in\eps D$
on a tail. Since $\eps D$ is closed, $u-u_n\in\eps D$ there too. Thus $u$
lies in the span and convergence holds in the gauge. Call this Banach
space the space of the disc.

Put $a=e^{-1}$ and $t=e^{-z}$. On the bidisc $|W_{mn}(w,t)|\le3|t|^n$
by the maximum principle for $W_{mn}/t^n$. Its $t$-coefficients are
bounded by $3$ for $|w|\le1$ by Fourier integration. Thus $U_n(t)$ is a
finite Laurent polynomial in $t$ with coefficients in $Y_0\cap Y_1$.

\begin{remark}[The identity at one]
Take $J=256$ and let $A$ be the space of the disc generated by $K$. The inclusion
$(A,Y_1)\hookrightarrow(Y_0,Y_1)$ is compact at zero and the identity at
one. Now $f_n(z)=h_n(t)U_n(t)$ is analytic in $Y_1$, of norm at most $4$
on the strip since
$|w|=a\le|t|$. Its left trace has $A$-norm at most one and is continuous
there by finite dimensionality of its span. Hence $f_n/4$ has cost at
most one. At $w=t=r=e^{-\theta}$ the $n$th row of $f_n/4$ tends to $1/4$, while
every other row is bounded by $3r^n/4$. By \eqref{probe} the images for
large $n$ are pairwise more than $1/8$ apart, so the inclusion is not
compact at $\theta$.
\end{remark}

\begin{proof}[Proof of the theorem from Lemma~\ref{columns}]
\emph{The mirror.} A superscript $\#$
conjugates coefficients: $h^\#(v)=\ov{h(\bar v)}$. Set
\[
 d_n(t)=h_n(t)h_n^\#(a/t),\qquad
 M_n(v)=\tfrac12\big(L_n(v)+L_n^\#(1/v)\big).
\]
On $\T$, $M_n=\Re L_n$. Give each direction half the diagonal:
\begin{equation}\label{mirror}
 F_n(z)_m(w)=d_n(t)\left[W_{mn}(w,t)+W_{mn}^\#(a/w,a/t)
                       +\ind_{\{m=n\}}M_n(w/t)\right].
\end{equation}
For fixed $n$ the bracket is a finite Laurent polynomial in $t$ with
coefficients in $Y_0\cap Y_1$, since $|a/w|\le1$ on $a\le|w|\le1$.
Pad by zero below $J$. By \eqref{bounds} each power $w^j$ in row $m$ has
$|j|\ge m$. Thus $F_n$ takes values in $B_0\cap B_1$ and, as a $Y_0$-valued
function, is holomorphic near the closed strip.

\smallskip
\noindent\emph{Both boundaries.} Put $K_s=\{F_n(s+iv):n\ge J,\ v\in\mathbb R\}$.
On $|w|=|t|=1$ the reflected $W$ costs at most $3a^n$ and replacing $L_n$
by $M_n$ costs at most $\delta_n$. Thus $F_n(iv)$ is within $3a^n+\delta_n$
in $Y_0$ of $h_n^\#(a/t)h_n(t)U_n(t)\in\ov\D\cdot K$. This last set is relatively
compact, and each loop is continuous and periodic. Hence $K_0$ is relatively
compact. For $K_1$ observe that, for $\xi\in\T$,
\[
 F_n(1+iv)_m(a\bar\xi)=\ov{F_n(iv)_m(\bar\xi)} .
\]
Conjugation is an isometry between the two boundary models. Thus each
$K_s$ is relatively compact in $B_s$ and lies in the closed ball about zero of radius
\[
  \gamma_J=1+16/(J-1)+1/J+3a^J+\delta_J\longrightarrow1 .
\]

\smallskip
\noindent\emph{One inclusion.} Choose $J$ with $\gamma_J^{-1}>1-\eps$.
Let $A_s$ be the space of the disc generated by $\gamma_J^{-1}K_s$ in $B_s$.
Both inclusions are compact contractions and agree as arrays on the
intersection. Their common inclusion $T$ cannot increase costs, so
$\norm{T_\theta}\le1$.
For each $n$ the strip values of $F_n$ span a finite-dimensional space.
Either boundary loop spans it: a linear functional annihilating the loop
annihilates the column by three lines. Thus the span lies in
$A_0\cap A_1$. Equivalence of norms there and periodicity give an
admissible representative $F_n/\gamma_J$ of cost at most one.

\smallskip
\noindent\emph{Now move the row.} Fix $0<\theta<1$. Both $r$ and $a/r$
are strictly below one, so $d_n(r)\to1$. Since $M_n(1)=\Re L_n(1)\to1$,
\[
 F_n(\theta)_n(r)\longrightarrow1,\qquad
 |F_n(\theta)_m(w)|\le3\big(r^n+(a/r)^n\big)
        \quad(m\ne n,\ a\le|w|\le1).
\]
Thus $x_n=F_n(\theta)/\gamma_J$ lies in the source unit ball and every fixed
row tends to zero in both endpoint norms. For each centre $y\in B_\theta$,
\[
 \norm{T_\theta x_n-y}_{B_\theta}
 \ge \gamma_J^{-1}|F_n(\theta)_n(r)|-|(\mathcal E y)_n(1)|.
\]
The right-hand side tends to $\gamma_J^{-1}$. For any finite list of centres
and $0<\rho<\gamma_J^{-1}$, all sufficiently late images miss all their
closed $\rho$-balls. Hence $\beta(T_\theta)\ge\gamma_J^{-1}>1-\eps$.
The same inclusion works for every $\theta$.
\end{proof}

\section{Two clocks and a correction}

How can we hide the diagonal term $L_n(w/t)$ on $\T$?
The $W_{mn}$ must conceal it there and disappear inside.
We adapt the collision argument and Fourier substitution of Liu and
Shen \cite[Lemma~2 and pp.~3--5]{LS} from their work on approximation
in $H^\infty(\D)$. We use a line of rows in place of a tree.

We telescope a sequence of row averages, leaving just the last row.
We correct successive differences to make their norms summable.
The corrections will give the $W_{mn}$. The last row, which remembers
the entire past, will supply the function of $w/t$.

Row $j$ has a clock that ticks at times $i/j^2$, $1\le i\le j^2$.
Order the events $v=(j,i)$ by time, breaking ties by increasing $j$.

\subsection*{What a row reads and writes}
Let $\Omega_n$ be the torus with one circle coordinate for each event
in rows $256,\ldots,n$, and put $\Omega=\bigsqcup_{n\ge256}\Omega_n$.
The clocks below $J$ still run, but corrections start at $J$.
A point $x\in\Omega_n$ is a \emph{run}: at event $v$ we read the
coordinate $x_v$.

In such a run, row $j$ stores a word of length $d_j=j^{12}$
on $q_j=j^3$ letters, initially all zeros. Absent rows have a separate
symbol. At an event $v=(j,i)$ read the words in rows $j-1,j,j+1$.
The resulting triple, together with a tag, is the \emph{record} $c$.
The tag is blank exactly when $j\ne n$. In the last row it is a Borel
function of the strictly earlier coordinates, specified in \S\ref{last}.
There are at most $1+j^2(2j^{50j^2})^{j^3}$ possible tags in all,
including the blank.

For each $j$ assign distinct permutations $\sigma_c$ of $1,\ldots,d_j$
to distinct records, once for all runs. Pad the three words to the
size and alphabet of row $j+1$. The record count is at most
\[
 (j+1)^{9d_{j+1}}j^{6+(1+50j^2)j^3}
 \le (j^{11})^{d_j-j^{11}}\le d_j!.
\]
Indeed, $1+a\le ja$ for $a\ge1$. For the middle inequality take twelfth
powers and use $d_{j+1}\le(21/20)d_j\le j^{13}$ and
$6+(1+50j^2)j^3\le57j^{11}$.
Write $[e^{2\pi i u}]_q=\lfloor qu\rfloor$ for $0\le u<1$.
With $z=x_v$, replace the word in row $j$ alone by
\[
                  \big([z^{\sigma_c(a)}]_{q_j}\big)_{a=1}^{d_j}.
\]

Compare runs $x,y$ at a common event $v$ with coordinates $z,z'$,
records $c,c'$ and $q=q_j$. Define a term $K_v$ and a multiplier $\mu_v$.
If $c=c'$, set $K_v=z\ov{z'}$, $\mu_v=1$. If the new words also agree,
the position of power one gives $|K_v-1|\le7/q$.

If $c\ne c'$, set $K_v=0$. Call agreement of the new words a
\emph{collision}. For this ordered pair of records fix positive integers
$h,k$ so that $|\mu_v|\le1/4$ at every collision, where
\[
  Z=z^h(z')^k,\qquad \mu_v=\frac{1-Z}{1-(1-64/q)Z}.
\]
Indeed, distinct permutations reverse two positions $a,b$. Take
$h=\sigma_c(a)-\sigma_c(b)>0$, $k=\sigma_{c'}(b)-\sigma_{c'}(a)>0$.
At a collision the ratios $z^{\sigma_c(\ell)}/(z')^{\sigma_{c'}(\ell)}$
for $\ell=a,b$ are within $7/q$ of one. Their quotient is $Z$, so
$|1-Z|\le16/q$. The denominator has modulus at least $64/q$, as needed.
For $\rho=1-64/q$ the two terms on the right of
$(1+\rho)(1-Z)=(1-\rho Z)+(\rho-Z)$ have equal modulus,
so always $|\mu_v|\le (1-32/q)^{-1}\le e^{64/q}$.

\subsection*{Why neighbouring rows almost cancel}
For a shared row write $S_j=j^{-2}\sum_{v\text{ in row }j}K_v$.
When both runs contain rows $j,j+1$, list the events of
these two rows in order, retaining the records from the full runs. Set
\begin{equation}\label{correct}
  C_j=\sum_v\alpha_v K_v\prod_{u>v}\mu_u,\qquad
  \alpha_v=\begin{cases}
    j^{-2}&\text{in row }j,\\
    -(j+1)^{-2}&\text{in row }j+1.
  \end{cases}
\end{equation}
The products use only this list. Otherwise set $C_j=0$.

\begin{lemma}\label{cancellation}
For $j\ge J$, $|C_j|\le16/j^2$ even for arbitrary records on the two
clocks, provided agreement at the next event implies equal writes at
the current one.
\end{lemma}

\begin{proof}
The proviso holds for any choice of tags: both rows read both words
and no intervening row can change either.
Scale to $a_v=j^2\alpha_v$, so $|a_v|\le1$. In each prefix $B=\sum a_v$
satisfies $|B|\le2$: the last tick times (initially zero) differ by at
most $j^{-2}$, even in a tie.

Starting at $R=0$, update
$R'=R\mu_v+a_vK_v$. Write $P=\exp(64\sum 1/q)$ over the prefix read so far,
using the alphabet size at each tick. We maintain
\[
     |R|\le8P,\qquad |R-B|\le4P\quad\text{if the next records agree}.
\]
The second bound is required only when there is a next event.

For matching current records, $|R'|\le4P+2+1$. If the next records
also agree, $|R'-B'|\le4P+7/q\le4P'$. For different current records,
$|R'|\le8Pe^{64/q}=8P'$. If the next records agree we have a collision,
so $|R'-B'|\le8P/4+2\le4P'$. This proves the induction. At the end
$P=\exp(64/j+64/(j+1))\le2$ and $R=j^2 C_j$.
\end{proof}

\subsection*{The corrected kernel}
On $\Omega_m\times\Omega_n$ put $\ell=\min(m,n)$ and
$G=S_{\min(J,\ell)}-\sum_{j\ge J}C_j$. Thus $G=S_\ell$ if $\ell<J$.
By Lemma~\ref{cancellation} the series
converges uniformly on $\Omega^2$ and $\norm G_\infty\le1+16/(J-1)<2$.
Each block is Borel. We need two facts about $G$.

\smallskip
\noindent\textit{Finitely many samples.}
For every $\delta>0$ there are $x_1,\ldots,x_b\in\Omega$ such that
\begin{equation}\label{sample}
  \forall x\in\Omega\quad\exists i\quad
  \sup_{y\in\Omega}|G(x,y)-G(x_i,y)|\le\delta .
\end{equation}
Truncate with error below $\delta/3$. For the finitely many rows used,
keep the presence flags, records and circle coordinates, filling absent
entries arbitrarily. The truncation is continuous in these data on a
compact product of finite sets and circles. Hence the sections of the
truncation, as functions of $y$, form a totally bounded family in the
supremum norm. Take a $\delta/3$-net among actual sections and restore
the tail. The map from a run to its records need only be Borel.

\smallskip
\noindent\textit{Fourier signs.}
Call a nonzero frequency on a run's torus \emph{positive} if its last
nonzero entry in event order is positive. Write $G_{mn}$ for the
restriction of $G$ to $\Omega_m\times\Omega_n$. We claim that
\begin{equation}\label{split}
          G_{mn}=H_{mn}+\ind_{\{m=n\}}S_n,\qquad
          \norm{H_{mn}}_\infty\le3 ,
\end{equation}
where $H_{mn}$ has strictly positive frequencies in each variable
separately. Indeed, replacing the multipliers by one gives
$S_{\min(J,\ell)}-\sum_{J\le j<\ell}(S_j-S_{j+1})=S_\ell$. For $m\ne n$ this
vanishes: just one run has a nonblank terminal tag. The remaining
error $H_{mn}$ has norm at most $\norm G_\infty+1\le 2+16/255<3$.

To see the sign of the error, use the same recurrence
$R\gets\mu_v R+a_vK_v$. The error relative to the scaled plain sum
increases by $(\mu_v-1)R$ with the \emph{old}
$R$. Both this $R$ and the pair of records at $v$ depend only on earlier
coordinates in the respective runs. For a fixed unequal pair,
\[
           \mu_v-1=-\frac{64}{q}\sum_{p\ge1}(1-64/q)^{p-1}Z^p
           \qquad(c\ne c').
\]
Even after multiplication by $R$ and the indicator of this record pair,
each term has powers $hp,kp>0$ at $v$ and uses no later coordinate.
Thus every frequency is positive in both variables. Geometric domination
allows termwise integration for each of the finitely many record pairs. This proves
\eqref{split}. Also $S_n$ has positive frequencies in $x$, since each
match is decided before $x_v$ is read. Hence so does $G_{mn}$.

\section{The last row}\label{last}

The diagonal in \eqref{split} presents a problem. A term $w^a t^{-b}$
with $b>a$ grows as the circles shrink together. We need opposite
frequencies of \emph{equal} size. We shall replace $S_n(x,y)$ by a
function of $x/y$ alone, changing at most one summand outside a small
exceptional set in the second variable.

In $\Omega_n$ write $v_i=(n,i)$ and $R_i=n^{50i}$. Let $\mathcal P_i$
be the common refinement of the grid of $R_i$ equal arcs and all uniform
grids of sizes $1,\ldots,n^{15}$, with the half-open convention above.
These partitions are nested since $R_i\mid R_{i+1}$. They have at most
$R_i+n^{30}\le2R_i$ cells,
and each cell has length at most $1/R_i$ in turns. At $v_i$ use the tag
\[
                 \big(i,(\mathcal P_i(x_u))_{u<v_i}\big),
\]
where $\mathcal P_i(z)$ denotes the cell containing $z$. There are at most
$n^3$ events, so the count including the blank is at most
$1+n^2(2n^{50n^2})^{n^3}$.

For two runs in $\Omega_n$ the records at $v_i$ agree exactly when
the tags agree. Indeed, the small grids recover every earlier power
label, since
\[
         [z^a]_q=[z]_{aq}-q[z]_a,\qquad
         a\le n^{12},\quad q\le n^3 .
\]
Earlier last-row tags agree by refinement. Induction from the initial
words now gives identical earlier writes, hence identical triples.
Thus, on $\Omega_n^2$,
\begin{equation}\label{hard}
 S_n(x,y)=\frac1{n^2}\sum_{i=1}^{n^2} x_{v_i}\ov{y_{v_i}}
          \prod_{u<v_i}\ind_{\{\mathcal P_i(x_u)=\mathcal P_i(y_u)\}} .
\end{equation}

Put $\eta=n^{-10}$. In circular distance from $1$ measured in turns,
let $p_i:\T\to[0,1]$ be one up to $\eta/R_i$, zero from $1/R_i$
onwards, and linear in between. Define
\[
 P_n(z)=\frac1{n^2}\sum_{i=1}^{n^2}z_{v_i}\prod_{u<v_i}p_i(z_u)
             \qquad(z\in\Omega_n).
\]
Then $\norm{P_n}_\infty\le1$, $P_n(\mathbf 1)=1$, and its spectrum is
positive: the last active coordinate of each summand has power one.

Here is why the mirror works. Take the \emph{last} nonzero product, say
at $i=j$. It tests every earlier $z_{v_i}$, forcing
$|\Im z_{v_i}|\le2\pi/R_j$ for $i<j$. Only the last phase can cost one.
After division by $n^2$ we get $|\Im P_n|\le n^{-2}+2\pi n^{-50}=\delta_n$,
also clear if all products vanish.

\begin{lemma}\label{replacement}
There is a Borel set $E_n\subset\Omega_n$ of measure at most $4n^{-5}$ with
\[
  \sup_x|S_n(x,y)-P_n(x/y)|\le n^{-2}+\ind_{E_n}(y).
\]
\end{lemma}
\begin{proof}
For every $i$ and $u<v_i$ exclude those $y$ for which $y_u$ lies within
$\eta/R_i$ of a cut of $\mathcal P_i$. There are at most $n^5$ pairs
and at most $2R_i$ cuts per partition, so their union $E_n$ has measure
at most $4n^5\eta$. On $E_n$ the difference is at most one, since the
two products multiplying each common phase lie in $[0,1]$.

Otherwise fix any $x$. If the products in \eqref{hard} and $P_n(x/y)$
first differ at $i$, some $u<v_i$ satisfies $\dist(x_u,y_u)>\eta/R_i$:
closer points would be in the same cell and give cutoff one. At every
$\ell>i$ this coordinate is still tested, and $1/R_\ell\le\eta/R_i$.
The points are now farther apart
than a cell length and outside the cutoff, so both later products vanish.
Only the $i$th summand can differ.
\end{proof}

\section{Back to one circle}

\begin{proof}[Proof of Lemma~\ref{columns}]
Write $\Omega_n=\T^d$ in event order. For $a\ge1$ let $\mathcal F_a$ be the
Fej\'er kernel of degree $a$. Smooth first, then restrict to a curve:
\[
    Q_{n,a}f(t)=(\mathcal F_a^{\otimes d}*f)
              (t^n,t^{nB},\ldots,t^{nB^{d-1}}),\qquad B=4a+1 .
\]
This positive contraction preserves the mean. Indeed, a surviving
nonzero frequency $\nu\in[-a,a]^d$ becomes
$n\sum_{\ell=1}^d\nu_\ell B^{\ell-1}$, whose sign is that of its last nonzero
digit since $a\sum_{\ell<k}B^{\ell-1}<B^{k-1}$. Thus only the constant term
contributes to the mean, and positive frequencies become integers at
least $n$.

Choose $Q_n=Q_{n,a_n}$ so that
$|(Q_n^xQ_n^y P_n(x/y))(1,1)-1|\le1/n$.
This is possible by continuity and Fej\'er convergence on the fixed
finite torus: at $(1,1)$ the curves always sample the identity.
No uniformity in dimension is needed. Put
\[
   V_{mn}=Q_m^x Q_n^y G_{mn},\qquad
   W_{mn}=Q_m^x Q_n^y H_{mn},\qquad
   L_n(w/t)=(Q_n^x Q_n^y P_n(x/y))(w,t).
\]
The last formula defines a polynomial $L_n$ divisible by $w^n$:
the frequencies of $P_n(x/y)$ are $(\nu,-\nu)$ with $\nu$ positive
and we used the \emph{same} substitution twice. By \eqref{split}, $V_{mn}$ is polynomial
in $w$ and $W_{mn}$ in both variables, with $w^mt^n\mid W_{mn}$.
Contractivity gives the bounds in \eqref{bounds}. Both averages use real
probability kernels, so they also preserve the bound on the imaginary
part: set $t=1$ to get $\norm{\Im L_n}_\T\le\delta_n$. For fixed $n$ the
finite frequency box of $Q_n$ bounds all $t$-degrees independently of $m$.
We retain $n\ge J$; then $H_{mn}=0$ for $m<J$, giving the zero padding.

\smallskip
\noindent\textit{One net for all columns.}
The vectors $V_n(t)=(V_{mn}(\cdot,t))_m$, $t\in\T$, form a relatively
compact family in $Y_0$. First average in $y$ on $\Omega_n$, obtaining
$v(x)=(Q_n^yG(x,\cdot))(t)$ for $x\in\Omega$. By \eqref{sample}, every such $v$ satisfies
$|v(x)-v(x_i)|\le\delta$ with the same $i=i(x)$. The vectors
$(v(x_i))_{i=1}^b$ are bounded. Choose a finite $\delta$-net among them in the
maximum norm. The corresponding functions give a $3\delta$-net in
supremum norm. Applying $Q_m^x$ on each component cannot increase the error.

\smallskip
\noindent\textit{Controlling the exceptional set.}
Only coordinate $n$ changes from $V_n$ to $U_n$ in \eqref{column}.
By positivity and Lemma~\ref{replacement}, for $t\in\T$,
\[
 \norm{U_n(t)-V_n(t)}_{Y_0}\le b_n(t):=n^{-2}+(Q_n\ind_{E_n})(t),
 \qquad \int_\T b_n\le n^{-2}+4n^{-5}.
\]
To turn this average into a uniform bound, replace each negative mode
$ct^{-k}$ of $nb_n$ by $\ov c t^k$.
The resulting polynomial $\varphi_n$ satisfies
\[
  \Re\varphi_n=nb_n\text{ on }\T,\qquad
  \varphi_n(0)=n\int_\T b_n,\qquad h_n(t):=\frac1{1+\varphi_n(t)} .
\]
By the minimum principle $\Re\varphi_n\ge0$ on $\ov\D$.
Thus $h_n$ is holomorphic near $\ov\D$, with $|h_n|\le1$ on $\ov\D$
and $|h_n|b_n\le b_n/(1+nb_n)\le1/n$ on $\T$. Borel--Carath\'eodory
applied to $-\varphi_n$ gives
\[
        |\varphi_n(r)|\le \varphi_n(0)\,\frac{1+|r|}{1-|r|}\longrightarrow0
                       \qquad(r\in\D\text{ fixed}).
\]
Hence $h_n(r)\to1$. Now $h_n(t)U_n(t)$ is within $1/n$ of $h_n(t)V_n(t)$.
The latter vectors have norm at most $\norm G_\infty\le1+16/(J-1)$
and lie in the compact set
$\ov\D\cdot\ov{\{V_n(t):n\ge J,\ t\in\T\}}$.
Each loop $t\mapsto h_n(t)U_n(t)$ is continuous by the finite Laurent
expansion of $U_n$. Hence $K$ is relatively compact.
\end{proof}

\subsection*{Continuity, one coordinate at a time}
Polynomial coordinates do not put us in the continuous $\ell^\infty$-valued
case of \cite[p.~359]{CKM}. In either $K$ or $K_0$, every Fej\'er mean
of degree below $m$ vanishes in row $m$: all its frequencies have modulus
at least $m$. If every member of the family were continuous into
$\ell^\infty$, these means would converge uniformly on the family by
contractivity and relative compactness. Its row norms would therefore
tend uniformly to zero. Yet the mean value formula gives
\[
        \int_\T h_n(t)U_{nn}(t,t)\,d\mu(t)
             =h_n(0)L_n(1)\longrightarrow1 .
\]
Since $h_n^\#(a/t)\to1$ uniformly on $\T$, the reflected left loops
differ by $o(1)$ in $Y_0$. Thus $K$ and $K_0$ each contain a member
with no continuous realisation, as does $K_1$ by conjugation.

\smallskip
\noindent\textit{A point of comparison.}
The proposed affirmative proof in \cite[Main Theorem, step~5]{P} applies
Hahn--Banach separately at the two endpoints to extend rank-one maps.
Interpolation requires the two extensions to agree on the intersection;
they need not.
On the diagonal of $\C^2$ take $(u,u)\mapsto u$. An extension $ax+by$
has $a+b=1$. For the norms $\max(|x|,|y|/2)$ and $\max(|x|/2,|y|)$
its norms are $|a|+2|b|$ and $2|a|+|b|$. Thus the unique norm-preserving
extensions are respectively $(x,y)\mapsto x$ and $(x,y)\mapsto y$.

\smallskip
\noindent\textit{What Lean checks.}
In the Lean~4.36.0 companion, \texttt{TerminalRows.Paper.near\_one}
proves the theorem from the construction, including the choice of $J$,
both compact contractions and the bound for $\beta$ against arbitrary centres.
In the namespace \texttt{TerminalRows.QuestionC}, \texttt{quantitative}
proves the strip formulation in \texttt{QuestionC.lean} and
\texttt{negative} proves the corollary. The companion also proves the three
lemmas, the identity-at-one remark and the two closing observations.
The complete formalisation passed all six kernel checks
in paranoid mode on a single export. Each project module
also passed individual paranoid replay.
See \texttt{anc/README.md} for the proof guide and
reproduction instructions.

\smallskip
\noindent\textit{Acknowledgement.} AI tools helped develop, formalise and present the proof.

\end{document}